\documentclass[12pt,a4paper]{amsart}

\usepackage{fullpage}

\usepackage{graphicx} 
\usepackage[utf8]{inputenc}
\usepackage[english]{babel}
\usepackage[T1]{fontenc}
\usepackage{amssymb}
\usepackage{mathtools}
\usepackage{amsfonts}
\usepackage{amsmath}
\usepackage{amsthm}
\usepackage{mathrsfs}
\usepackage{changepage}
\graphicspath{{images/}}
\usepackage{fancyhdr}
\usepackage{csquotes}

\usepackage{hyperref}
\hypersetup{
	colorlinks=true,
	linkcolor=blue,
	citecolor=blue,
	urlcolor=blue,
	pdfauthor={Mohammad Alattar, Diego Corro and John Harvey},
    pdftitle={Counterexample to Klingenberg-Sakai conjecture}
}

\DeclareMathOperator{\diam}{diam}

\newtheorem{theorem}{Theorem}  

\theoremstyle{plain}

\theoremstyle{definition}

\newtheorem*{remark}{Remark}

\usepackage[reftex]{theoremref}

\newcommand{\sph}{\mathbb{S}}
\newcommand{\N}{\mathbb{N}}
\newcommand{\R}{\mathbb R}
\newcommand{\C}{\mathbb C}
\newcommand{\Z}{\mathbb Z}

\newcommand{\Sp}{\mathrm{Sp}}
\newcommand{\Sec}{\mathrm{Sec}}

\DeclareMathOperator{\injrad}{injrad}
\DeclareMathOperator{\vol}{Vol}

\numberwithin{equation}{section}
\numberwithin{thm}{section}

\usepackage{setspace}

\theoremstyle{remark} 

\author[M. ALATTAR]{Mohammad Alattar$^\star$}
\address[M. ALATTAR]{Department of Pure Mathematics
and Mathematical Statistics\\
University of Cambridge\\
Centre for Mathematical Sciences\\
Wilberforce Road\\
Cambridge CB3 0WB\\
United Kingdom\\}
\email{maa254@cam.ac.uk}
\thanks{$^\star$M. Alattar acknowledges support from the Department of Pure Mathematics and Mathematical Statistics (DPMMS) at the University of Cambridge.
 }
\author[D. CORRO]{Diego Corro$^\ast$}
\address[D. CORRO]{
}
\email{diego.corro.math@gmail.com}
\thanks{$^{*}$Supported by a UKRI Future Leaders Fellowship [grant number MR/W01176X/1; PI: J Harvey]}
\author[J. HARVEY]{John Harvey$^\dagger$}
\address[J. HARVEY]{School of Computational and Mathematical Sciences, Cardiff University, Cardiff, UK.}
\email{HarveyJ13@cardiff.ac.uk}
\thanks{$^{\dagger}$Supported by a UKRI Future Leaders Fellowship [grant numbers MR/W01176X/1 and UKRI4727; PI: J Harvey]}
\date{\today}

\title{The Klingenberg--Sakai conjecture and uniform positive pinching on $\sph^2 \times \sph^3$}

\begin{document}

\begin{abstract}
The Klingenberg--Sakai conjecture asks whether, given a closed simply-connected manifold $M$,  there exists a constant $i(M,\delta)>0$  such that for any Riemannian metric $g$ on $M$ with $0<\delta\leq \Sec(g)\leq 1$ we have $\injrad(g)\geq i(M,\delta)$. In this note we give a counterexample to this conjecture. Namely, we construct a sequence $\{g_m\}_{m\in\N}$ of Riemannian metrics on $\sph^2\times \sph^3$ such that for some constants $\delta,D>0$ we have $0<\delta\leq \sec(g_m)\leq 1$ and $\diam(g_m)\leq D$, but with $\injrad(g_m)\to 0$ as $m\to \infty$.
\end{abstract}

\maketitle

In 1986, Klingenberg and Sakai \cite{klingenberh-sakai-original} asked whether for a closed simply-connected manifold $M$ and $0<\delta \leq 1$, there must exist a constant $i(M,\delta)>0$ such that for any $\delta$-pinched Riemannian metric $g$ on $M$, i.e. \[0< \delta \leq \sec_g \leq 1,\] the injectivity radius of $(M,g)$ is bounded below by $i$. In other words: is it possible for a manifold to collapse under uniform positive pinching of sectional curvature, and a uniform upper bound on the diameter. This is now known as the Klingenberg--Sakai Conjecture, but the question has been of interest since before it was formally stated in this way.

In this paper, we provide a sequence of metrics on $\sph^2 \times \sph^3$ which collapse under uniform positive pinching, showing the conjecture to be false.

\begin{theorem}\label{main_thm}
The manifold $\sph^2 \times \sph^3$ admits a sequence of Riemannian metrics $g_m$ with sectional curvature $0 < \delta \leq \sec(g_m) \leq 1$, $\diam(g_m)\leq D$, and $\injrad(g_m) \to 0$, for some $\delta, D>0$. These metrics converge in the Gromov--Hausdorff sense to a smooth metric of positive sectional curvature on $\sph^2 \times \sph^2$. In particular, the Klingenberg--Sakai Conjecture is false.
\end{theorem}

The shortage of examples of positively curved metrics has always been relatively mysterious, lacking substantial theoretical explanation. Recently, many results have appeared that demonstrate the existence of metrics of positive sectional curvature on various manifolds. However, this conjecture benefits from a strong base of theoretical support.

Pogorelov showed that the conjecture holds true when the dimension of $M$ is $2$ \cite{Pogorelov}. In his celebrated work \cite{klingenberg-contribution-to-riemannian-geo}, Klingenberg established that the conjecture holds true whenever the dimension of $M$ is even and $\delta>0$ is arbitrary. 

The odd-dimensional case proved substantially harder than its even-dimensional counterpart. Nevertheless, there was  evidence that the conjecture held true in this case as well. Indeed, Burago and Toponogov \cite{burago-toponogov} showed that the conjecture is true when the dimension of $M$ is $3$ and $\delta>0$ is arbitrary (in fact, in this case, the conjecture is true under weaker conditions). What about higher dimensions? Klingenberg showed in \cite{klingenberg-1961-m-odd-delta-positive}  that  the conjecture is true if $\delta>\frac{1}{4}$. In fact, in this case one can push this value down to $\delta\geq \frac{1}{4}$ as a consequence of the independent celebrated 1980 work due to Cheeger and Gromoll \cite{Cheeger-Gromoll} and Klingenberg-Sakai \cite{klingenberg-sakai-delta-atleast-14}.  Thus if there are any counterexamples, one would have to look at values below the $\frac{1}{4}$ threshold. However, Abresch and Meyer \cite[Theorem 1.1]{abresch-meyer} showed that the conjecture is true if $\delta\geq \frac{1}{4}-\epsilon$, where $\epsilon$ is rather small (in fact, one can take $\epsilon = 10^{-6}$, see \cite{abresch-meyer}).

Petrunin, Rong and Tuschmann made a significant advance \cite{petrunin-rong-tuschmann}, showing that for any dimension the conjecture holds when there is a metric $d_0$ on $M$ dominating the $\delta$-pinched Riemannian metrics on $M$. A metric $g$ is $d_0$-dominated if we have $d_g(x,y)\leq d_0(x,y)$ for all $x,y\in M$. Under these conditions, there is a constant $i(M, d_0, \delta)>0$ so that $\injrad_g \geq i$ \cite[Theorem 0.3$'$]{petrunin-rong-tuschmann}.  
The most natural example of this is where the metrics are obtained by means of a continuous variation. 

This result can be formulated  equivalently in terms of convergence: Let $\{g_\ell\}_{\ell\in \N}$ be a sequence of $\delta$-pinched Riemannian metrics on $M$ with uniformly bounded diameter and such that $\injrad(g_\ell)\to 0$ as $\ell\to \infty$, such that there exists a uniform limit $d_0$ on $M\times M$ of the distance functions $d_{g_n}$, then $\delta\leq0$ (see \cite[Theorem 0.3]{petrunin-rong-tuschmann}).

Building on this result, the conjecture could be proved in the case of $\pi_2(M)$ finite \cite{fang1999positive, petrunin1999diffeomorphism} or under other algebraic conditions \cite{fang2002second}.

\medskip

By work of Cheeger, Fukaya and Gromov, and later of Rong, collapsed metrics with sectional curvature bounded away from zero can be approximated by torus-invariant metrics with only small changes to the curvature bounds \cite{CheegerFukayaGromov1992, Rong1996, petrunin-rong-tuschmann,NaberTian2018}, and the torus actions can have nontrivial isotropy. Moreover, by \cite[Theorem 0.4]{petrunin-rong-tuschmann}, having a continuous path $g_\varepsilon$ of $\delta$-pinched Riemannian metrics with uniformly bounded diameter on a fixed manifold collapsing, i.e. their injectivity radius goes to $0$, implies that $\delta\leq 0$. In particular, collapsing the orbits of a fixed torus action as in \cite{CheegerGromov1986}, cannot yield a counterexample to the conjecture. 

This provides only one opening for a counterexample on a simply-connected manifold: a sequence of infinitely many $n$-torus actions on one manifold, all of which are inequivalent, with a sequence of accompanying invariant metrics of positive curvature, such that the diameter of the orbits goes to $0$. 
Examples of such a family of torus actions and geometries where the torus actions are supported on \emph{different} manifolds do exist.
For example, a sequence of Aloff--Wallach spaces  can collapse with uniformly pinched positive sectional curvature \cite{huang1981some, puttmann1999optimal}, demonstrating both the need to fix the manifold $M$ in the conjecture and the possibility of obtaining an example by varying actions over a common orbit space.

The easiest setting to investigate is the one where the $n$-torus acting is one dimensional and the actions are free and by isometries. This makes the manifold $M$ the total space of different principal circle bundles over potentially different base spaces. But under the lower curvature bound constraint, and the fact that the actions are by isometries, the base spaces have to be all homeomorphic to a fixed space $B$ due to the work of Perelman \cite{Perelman91,Kapvitch2007}. Since principal circle bundles over $B$ are classified by the second cohomology group, and only primitive elements of $H^2(B;\Z)$ correspond to a simply-connected total space, we require a sufficiently rich second cohomology group to generate several total spaces of principal circle bundles. In dimension $4$, there is an extensive list of such manifolds (see for example \cite{FarrellWu2019, CorroGalazGarcia2020}), which includes $\sph^2\times \sph^2$. Moreover, every primitive element of $H^2(\sph^2\times \sph^2;\Z)\cong \Z\oplus \Z$ corresponds to a bundle with total space $\sph^2\times \sph^3$.

With the recent different constructions of positively curved metrics on $\sph^2 \times \sph^2$, see \cite{brendle2026metrics2timess2, burago2026rigiditypositivecurvaturenear, fang2026positivelycurvedmetricss2times,CavenaghiGeorgievSperanca2026}, the approach of looking for metrics of positive sectional curvature on $\sph^2\times \sph^3$, such that different circle actions act by isometries, to construct a counterexample became feasible.

Our strategy is as follows: we use an already known metric of positive curvature on $\sph^2 \times \sph^3$ as an initial bundle \cite{guo2026metricpositivesectionalcurvature, ottenburger2026geometricdeformationstopologypositive, jiang2026positivesectionalcurvatures2times}. 
Lifting the metric to $\sph^3 \times \sph^3$ provides a $T^2$-invariant metric without any particular curvature bounds.
Varying the vertical direction of the bundle within this $T^2$ creates a sequence of metrics on $\sph^2 \times \sph^3$, each with free circle actions.
The curvature of these metrics on $\sph^2\times \sph^3$ is controlled by the method of converging horizontal planes used by Huang to control the pinching of Aloff--Wallach spaces \cite{huang1981some}, and by Eschenburg to show that the curvature bounds of a sequence of biquotients converged to that of a limiting homogeneous space \cite{eschenburg1982new}.
Unlike in the context of Huang and Eschenburg, this approach leverages the method of converging planes without any control on the ambient metric within which the submersions vary.

\begin{proof}[Proof of Theorem \ref{main_thm}]
Let $g_0$ be the $\Sp(1)$-invariant metric of positive sectional curvature on $\sph^2 \times \sph^3$ identified by Jiang \cite{jiang2026positivesectionalcurvatures2times}, rescaled to have $0 < 2\delta \leq \sec_{g_0} \leq 1- \delta$ for some $\delta > 0$. Recall that the $\Sp(1)$ action is free and is entirely on the second factor.

Let $\omega \in \Omega^2(\sph^2 \times \sph^3)$ be an $\Sp(1)$-invariant 2-form with $[\omega] \in H^2(\sph^2 \times \sph^3;\Z)$ a generator. The existence of $\omega$ is guaranteed by averaging arguments: a concrete example can be obtained by pulling back the volume form on $\left( \sph^2 \times \sph^3 \right) / \Sp(1) \cong \sph^2$ and normalising appropriately.

Let $\pi\colon \sph^3 \times \sph^3 \to \sph^2 \times \sph^3$ be the unique principal circle bundle over $\sph^2 \times \sph^3$, with total space simply connected. Observe that this is the pullback of the Hopf fibration over $\sph^2$ via the projection $\sph^2\times \sph^3\to \sph^2$ onto the first factor. Let $\theta \in \Omega^1(\sph^3 \times \sph^3)$ satisfy $d \theta = \pi^* \omega$ and consider the connection metric $h = \pi^*g_0 + \theta^2$. The curvature of this metric is not relevant to the argument. We set $D = \diam(h)$.

The $\Sp(1)$ action lifts to a free isometric action on $(\sph^3 \times \sph^3, h)$, acting only on the second factor. By construction, the principal circle action is free and acts only on the first factor. Fixing a circle subgroup of $\Sp(1)$ gives a free $T^2$ action by isometries on $(\sph^3 \times \sph^3, h)$, with one generator acting on the first factor and one on the second.

We have a smooth orbit space $\left( \sph^3 \times \sph^3 \right) / T^2 \cong \sph^2 \times \sph^2$ and the intermediate quotient by any circle subgroup is a simply-connected principal circle bundle over $\sph^2 \times \sph^2$, hence diffeomorphic to $\sph^2 \times \sph^3$.

Taking now $T^2\subset \C\times \C$, for $(z_1,z_2)\in \Z^2$ coprime we define a circle subgroup $\sph^1(z_1,z_2)\subset T^2$ as $\sph^1(z_1,z_2)=\{(e^{iz_1t},e^{iz_2t})\mid t\in [0,2\pi]\}$. We call the line in $\R^2$ spanned by  $(z_1,z_2)$ the \emph{direction} of the subgroup.

Pick a sequence of circle subgroups $\sph^1_m \subset T^2$ such that the direction of $\sph^1_m$ converges to the direction of the principal circle action. This results in a sequence of Riemannian submersions on $(\sph^3 \times \sph^3, h)$ with horizontal distributions converging smoothly to the horizontal distribution of $\pi$. By work of Eschenburg \cite{eschenburg1982new}, the curvature bounds on these quotients $(\sph^2 \times \sph^3, g_m)$ converge to the curvature bounds of $\left( \sph^2 \times \sph^3, g \right)$, yielding a sequence of metrics on $\sph^2 \times \sph^3$ with uniformly pinched positive curvature. All of these metrics have diameter bounded by $D$ and, for large $m$, we have $0 < \delta \leq \sec_{g_0} \leq 1$.

As $m \to \infty$, the orbits of the circle actions grow dense inside the $T^2$ orbits and the orbit length grows unboundedly. By the coarea formula, $\vol(g_m) \to 0$. It follows by G\"{u}nther's volume comparison theorem that $\injrad(g_m)\rightarrow 0$ (see \cite{gunther2022einige}).

Now observe that by construction (see \cite{Fukaya1986} and \cite{Rong-notes}),
\[ (\sph^3\times \sph^3,\sph^1_m)\underset{\text{eq-GH}}{\rightarrow}(\sph^3\times \sph^3,T^2) \quad \text{as $m\to \infty$}.\] 
Thus, 
\[\frac{\sph^3\times \sph^3}{\sph^1_m}\underset{\text{GH}}{\rightarrow}\frac{\sph^3\times \sph^3}{T^2} \quad \text{as $m\to \infty$},\]
which is isometric to $(\sph^2 \times \sph^3, g_0) / \sph^1$ for a circle subgroup of $\Sp(1)$, and hence a smooth metric of positive sectional curvature on $\sph^2 \times \sph^2$.
\end{proof}

\begin{remark}
We remark that a proof of this result is also possible using the metrics constructed by Ottenburger \cite{ottenburger2011simplytangentiallyhomotopyequivalent}. However, the invariant actions in that case are not free, so that the limit space is an orbifold. This approach was followed by the authors in an earlier version of this work and, very shortly afterwards, a similar approach was used independently by Ge, Jiang, Qian and Tuschmann \cite{ge2026counterexampleklingenbergsakaiconjecture}.
\end{remark}

\subsection*{Declaration on AI Usage.}\hfill\\
This paper is entirely the intellectual work of the authors. Large language models were used as support tools to enhance literature searches and for performing final checks. The authors take full responsibility for the content of the manuscript.

\subsection*{Acknowledgments}\hfill\\
This material is based in part upon work supported by the National Science Foundation under Grant No. DMS-1928930, while J. Harvey was in residence at the Simons Laufer Mathematical Sciences Institute in Berkeley, California, during Fall 2024. 

\noindent D. Corro thanks Wilderich Tuschmann and Alexander Lytchak for useful conversations about collapsing with bounded curvature. He also acknowledges complementary access to ChatGPT, via the ``ChatGPT for Academic Researchers'' program.

\noindent M. Alattar acknowledges support from the Department of Pure Mathematics and Mathematical Statistics (DPMMS) at the University of Cambridge.

\bibliographystyle{siam}
		\bibliography{References}
\end{document}